\documentclass[12pt,a4paper]{article}

\usepackage{latexsym}
\usepackage{amsmath}
\usepackage{amssymb}
\usepackage{amsthm}
\usepackage{amscd}
\usepackage{mathrsfs}
\usepackage[all]{xy}
\usepackage{graphicx}
\usepackage{comment}
\usepackage{arydshln}

\usepackage{mathtools}

\mathtoolsset{showonlyrefs=true}

\newtheorem{thm}{Theorem}[section]

\newtheorem{lem}[thm]{Lemma}

\newtheorem{prop}[thm]{Proposition}

\newtheorem{defn}[thm]{Definition}
\newtheorem{assumption}[thm]{Assumption}
\newtheorem{rem}[thm]{Remark}

\DeclareMathOperator{\id}{id}

\DeclareMathOperator{\End}{End}
\DeclareMathOperator{\Hom}{Hom}

\DeclareMathOperator{\Mod}{Mod}

\DeclareMathOperator{\Aut}{Aut}

\DeclareMathOperator{\Sym}{Sym}
\DeclareMathOperator{\IC}{IC}

\DeclareMathOperator{\Fun}{Fun}

\DeclareMathOperator{\Map}{Map}
\DeclareMathOperator{\Alg}{Alg}
\DeclareMathOperator{\Cat}{Cat}
\DeclareMathOperator{\Stab}{Stab}

\newcommand{\cf}{\textit{cf.\ }}

\makeatletter

\@addtoreset{equation}{section}
\makeatother

\newcommand{\mb}{\mathbb}
\newcommand{\mc}{\mathcal}

\newcommand{\gr}{\mathrm{gr}}

\begin{document}
\title{Derived and truncated Hecke categories of Langlands dual groups}
\author{Naoki Imai}
\date{}
\maketitle

\begin{abstract}
For a connected reductive group over an algebraically closed field and its 
Langlands dual group over another algebraically closed field, we construct a monoidal equivalence between their truncated convolution Hecke categories. We also construct a monoidal equivalence between their derived Hecke categories. 
\end{abstract}

\section{Introduction}\label{sec:introduction}
In this paper, 
we compare the derived and truncated  Hecke categories of Langlands dual groups. 
Let $k$ be an algebraically closed field. 
Let $G$ be a connected reductive group over $k$ with a Borel pair $T\subset B$. 
Let $W_G$ denote the Weyl group of $G$. 
Let $\ell$ be a prime different from the characteristic of $k$. 
We put 
$V_G =X^*(T)\otimes_{\mathbb{Z}}\overline{\mathbb{Q}}_{\ell}$, 
where $X^*(T)$ is the group of characters of $T$. 
Then $W_G$ naturally acts on $V_G$. 

We write $\mathcal{D}_G$ 
for the derived Hecke category of $\overline{\mathbb{Q}}_{\ell}$-sheaves for $G$. 
For a two-sided cell $c$ of $W_G$, 
we write $\mathcal{C}_{G,c}$ 
for the truncated convolution Hecke category for $c$. 
We put 
$L_k =( \varprojlim_{n} \mu_{\ell^n}(k) )\otimes_{\mb{Z}_{\ell}} \overline{\mathbb{Q}}_{\ell}$. 

\begin{thm}\label{thm:main}
Let $k'$ be an algebraically closed field of characteristic different from $\ell$. 
Let $\widehat{G}$ be the dual group over $k'$ of $G$. 
\begin{enumerate}
\item\label{item:main-truncated} 
Let $c$ be a two-sided cell of $W_G$. We fix 
a $W_G$-equivariant isomorphism 
$\theta \colon V_{G^{\mathrm{der}}}\otimes_{\overline{\mathbb{Q}}_{\ell}} L_k^{-1}
\xrightarrow{\sim}V_{\widehat{G}^{\mathrm{der}}}\otimes_{\overline{\mathbb{Q}}_{\ell}} L_{k'}^{-1}$. 
Then this determines a $\overline{\mathbb{Q}}_{\ell}$-linear monoidal equivalence
\[
F_{\theta,c} \colon \mathcal{C}_{G,c}\xrightarrow{\sim}\mathcal{C}_{\widehat{G},c}
\]
as in Theorem~\ref{thm:independent-cells}.
\item\label{item:main-derived} We fix a $W_G$-equivariant isomorphism
$\vartheta \colon V_G\otimes_{\overline{\mathbb{Q}}_{\ell}} L_k^{-1}
\xrightarrow{\sim}V_{\widehat{G}}\otimes_{\overline{\mathbb{Q}}_{\ell}} L_{k'}^{-1}$. 
Then this determines an exact $\overline{\mathbb{Q}}_{\ell}$-linear monoidal equivalence 
\[
 F_{\vartheta} \colon \mathcal{D}_G\xrightarrow{\sim}\mathcal{D}_{\widehat{G}}
\]
as in Theorem~\ref{thm:general-derived}.
\end{enumerate}
\end{thm}

We use Soergel bimodules for both proofs. 
Our main interest is in the case where 
$k$ is an algebraic closure of a finite field and 
$k'=\overline{\mathbb{Q}}_{\ell}$. 

\paragraph{Acknowledgements.} 
The author thanks Kohei Yahiro and Xinwen Zhu for helpful conversations.

\paragraph{Use of AI.}
AI is used for discussing mathematical contents, 
searching the literature, checking standard notation, and proofreading. 

\subsection*{Notation}
\begin{itemize}
\item 
For a group object $H$ in an $\infty$-topos, 
let $\mathsf{B}H$ denote the delooping of $H$. 
\item 
For a graded module $M$ and a morphism $f$ of graded modules, 
let $M_i$ and $f_i$ denote the degree $i$ parts, and 
define the graded module $M\langle n\rangle$ by 
$M\langle n\rangle_i=M_{i+n}$ for $n \in \mathbb{Z}$. 
\item 
For a family of objects $\{ E_i\}_{i \in I}$ of an additive category, 
let $\operatorname{add}\{E_i \mid i \in I \}$ denote the full subcategory of finite direct sums of $E_i$ for $i \in I$. 
\item 
For a monoidal functor $F \colon \mc{C} \to \mc{C}'$ and $X,Y \in \mc{C}$, let $\phi_{X,Y}^{F} \colon F(X) \otimes F(Y) \simeq F(X \otimes Y)$ be the tensorator of $F$. 
\end{itemize}

\section{Additive Hecke category}\label{sec:semisimple}

\subsection{Soergel bimodule}\label{sec:cartan-hypercohomology}
Let $\Lambda$ be a commutative ring. 
Let $(W,S)$ be a Coxeter system. We write $l$ for the length
function of $W$. Let $V$ be a finite free $\Lambda$-representation of $W$. 
We put $R=\Sym_{\Lambda}(V)$ with $V$ in degree $2$. 
We write $\operatorname{Bimod}^{\gr}(R)$ for the monoidal category of graded $R$-bimodules, where the monoidal structure is given by tensor products over $R$. 
Let $\mathrm{Ex}(S)$ be the set of finite sequences of elements of $S$. 
For $\underline{s}=(s_1,\ldots,s_n) \in \mathrm{Ex}(S)$, 
we put 
\begin{equation}\label{eq:word-bimodules}
	U_{\underline{s}}
	=R\otimes_{R^{s_1}}R\otimes_{R^{s_2}}\cdots\otimes_{R^{s_n}}R.
\end{equation}

We define
$\mathscr{U}(W,V)$ as the full subcategory of $\operatorname{Bimod}^{\gr}(R)$ consisting of 
$U_{\underline{s}}$ for $\underline{s} \in \mathrm{Ex}(S)$. 
We define $\operatorname{SBim}(W,V)$ as the closure of $\mathscr{U}(W,V)$ in $\operatorname{Bimod}^{\gr}(R)$ 
under finite sums, grading shifts and retracts.

\begin{defn}[{\cite[Definition~1.5]{SoeKLP}}]\label{def:reflection-faithful}
We say that a finite-dimensional representation $X$ of $W$ over a field of
characteristic different from $2$ is reflection-faithful if the following conditions hold: 
\begin{enumerate}
\item 
The representation $X$ is faithful. 
\item 
For every $w\in W$, the fixed subspace $X^w$ has codimension
one in $X$ if and only if $w$ is a reflection element of $W$. 
\end{enumerate}
\end{defn}

\begin{assumption}\label{ass:reflection-faithful-reduction}
The ring $\Lambda$ is a Noetherian complete local domain such that  $2\in\Lambda^\times$ and $\overline{V}=V/\mathfrak{m}V$ is
reflection-faithful, where $\mathfrak{m}$ is the maximal ideal of $\Lambda$. 
\end{assumption}

\begin{prop}\label{prop:soergel-indecomposables}
Suppose Assumption~\ref{ass:reflection-faithful-reduction} holds.
For $w\in W$ and each reduced expression $\underline{s}$ of $w$,
the bimodule $U_{\underline{s}}$ has, up to isomorphism,
a unique indecomposable direct summand $I_{\underline{s}}$ which is not isomorphic to a grading shift of a sub-bimodule of $U_{\underline{s'}}$ for any reduced expression $\underline{s'}$ of $w' \in W$ with $l(w') <l(w)$. 
The isomorphism class of $I_{\underline{s}}$ depends only on $w$. 
Moreover, we have 
$I_{\underline{s},0}=\Lambda(1\otimes\cdots\otimes1)$. 
\end{prop}
\begin{proof}
Let $J$ be a finite subset of $S$. Let $W_J$ be the subgroup of $W$ generated by $J$. 
Then $(W_J,J)$ is a Coxeter system, and its length function is equal to $l|_{W_J}$ by 
\cite[Chap.~IV, \S~1, no.~8, Cor.~4 and Th\'{e}or\`{e}me 2]{BourLie46En}. 
The reflections of $W_J$ are 
the reflections of $W$ in $W_J$ by \cite[Lemma~4.2.3]{DavGeoTop}. 
Thus $\overline{V}|_{W_J}$ is reflection-faithful. 
By taking $J$ sufficiently large, the question is reduced to the case where $S$ is finite. 

For $s \in S$, 
the $(-1)$-eigen-submodule of $V$ with respect to the action of $s$ is 
free of rank one since $2 \in \Lambda^{\times}$, $\Lambda$ is local and 
$\overline{V}$ is reflection-faithful. 
Choose a generator $\alpha_s$ of the $(-1)$-eigen-submodule of $V$, 
and define $\alpha_s^{\vee} \in \Hom_{\Lambda}(V,\Lambda)$ by 
$(1-s)v=\alpha_s^\vee(v)\alpha_s$. 
For each non-simple reflection $t$ of $W$, choose an expression $t=wsw^{-1}$ with $s \in S$ and $w \in W$, and put 
$\alpha_t=w(\alpha_s)$ and $\alpha_t^{\vee}=w(\alpha_s^{\vee})$. Then we have $(1-t)v=\alpha_t^\vee(v)\alpha_t$. 

For distinct reflections $t,u$, the reductions
of $V^t$ and $V^u$ are distinct hyperplanes by \cite[Remark~1.6]{SoeKLP} 
and span $\overline{V}$. By Nakayama's lemma, $V^t+V^u=V$, so we have 
$(1-u)V^t=(1-u)V=\Lambda\alpha_u$. 
Then $v \in V^t$ such that $(1-u)v=\alpha_u$ satisfies 
$\alpha_t^{\vee}(v)=0$ and $\alpha_u^{\vee}(v)=1$. 
Therefore \cite[Assumption~3.2]{AbeBimHecke} is satisfied by  \cite[Lemma~3.3]{AbeBimHecke}. 

We put $Q=\operatorname{Frac}(R)$. 
Since $\overline{V}$ is faithful, the action of $W$ on $R$ is faithful. 
Then $M_Q^w$ in \cite[\S 2.2]{AbeBimHecke} can be recovered as 
$\{ x \in M \otimes_R Q\mid  \textrm{$xr=w(r)x$ for all $r \in R$}\}$. 
Therefore, for any $M$ in the essential image of the fully faithful functor in \cite[Remark~2.3]{AbeBimHecke}, every direct summand of $M$ is also in the essential image of the fully faithful functor. 
Hence the claims except the last one follow from 
\cite[\S~2.1 and Theorem~4.1(1), (4)]{AbeBimHecke}. 

Moreover, by \cite[Theorem~4.1(1)]{AbeBimHecke}, there is a graded  surjection $I_{\underline{s}} \twoheadrightarrow R_w$, where $R_w$ is $R$ 
with right action twisted by $w$. 
Hence $I_{\underline{s},0}\twoheadrightarrow\Lambda$. 
Thus $I_{\underline{s},0}$ is a nonzero direct summand of
$U_{\underline{s},0}=\Lambda(1\otimes\cdots\otimes1)$.
Since $\Lambda$ is local, we have $I_{\underline{s},0}=U_{\underline{s},0}$. 
\end{proof}

For $w \in W$, we put $B_w=I_{\underline{s}}\langle l(w) \rangle$ choosing a reduced expression $\underline{s}$ of $w$, where $I_{\underline{s}}$ is a bimodule given by Proposition \ref{prop:soergel-indecomposables}. 
We note that $B_s=U_{(s)}\langle 1\rangle$ for $s\in S$. 

\begin{lem}\label{lem:soergel-flat-local-base-change}
Suppose that 
Assumption~\ref{ass:reflection-faithful-reduction} holds. 
Let $\Lambda \to \Lambda'$ be a flat local homomorphism such that 
$\Lambda'$ is a Noetherian complete local domain. 
We put $V'=V\otimes_\Lambda\Lambda'$. 
Then we have 
\[
 B_w\otimes_{\Lambda} \Lambda'\simeq B'_w 
\]
for $w\in W$, where $B'_w$ is the bimodule constructed from $V'$ over $\Lambda'$ in the same way as $B_w$. 
\end{lem}
\begin{proof}
We put $A=\End (B_w)$. 
Since $B_w$ is indecomposable, $A$ has no nontrivial idempotents. 
Hence the right $A$-module $A$ is indecomposable.
As $\Lambda$ is complete, $A \simeq \End_A (A)$ is local by 
\cite[Proposition~(6.10)(ii)]{CuReMetI}. 
We put $A'=A\otimes_{\Lambda} \Lambda'$. 
By the flatness of $\Lambda \to \Lambda'$, we have 
 $\End (B_w \otimes_{\Lambda} \Lambda') \simeq A'$. 
By the characterization in 
Proposition~\ref{prop:soergel-indecomposables}, 
it is enough to show that $A'$ is local. 

Let $\mathfrak{m}'$ be the maximal ideal of $\Lambda'$. 
By Proposition~\ref{prop:soergel-indecomposables}, 
restriction to 
$(B_w)_{-l(w)}\simeq\Lambda$ gives a surjection  $A\twoheadrightarrow\Lambda$. 
The induced map $A/\mathfrak{m} A\twoheadrightarrow \Lambda/\mathfrak{m}$ has nilpotent kernel, since it is the Jacobson radical of the finite-dimensional local algebra $A/\mathfrak{m} A$. Then the induced map 
$A'/\mathfrak{m}'A' \twoheadrightarrow \Lambda'/\mathfrak{m}'$ 
also has nilpotent kernel. 
Hence $A'$ is local, since 
$\mathfrak{m}'A'$ lies in the Jacobson radical of $A'$ as we can see by 
applying Nakayama's lemma to simple modules over $A'$. 
\end{proof}

\begin{prop}\label{prop:cartan-transport}
Let $\psi \colon (W,S)\xrightarrow{\sim}(W',S')$ be an isomorphism of Coxeter systems and $\theta \colon V\xrightarrow{\sim}V'$ a $\psi$-equivariant isomorphism of finite free $\Lambda$-representations. 
\begin{enumerate}
\item\label{en:equiT}
By restriction of scalar along 
$\Sym_{\Lambda}(\theta^{-1})$, 
we obtain a  
monoidal equivalence 
\[
 T_{\theta} \colon \mathscr{U}(W,V)\simeq\mathscr{U}(W',V') 
\]
with a canonical isomorphism $\iota_{\theta,\underline{s}} \colon T_{\theta}(U_{\underline{s}}) \simeq U'_{\psi(\underline{s})}$. 
This extends to a monoidal equivalence 
\[
	T_{\theta} \colon \operatorname{SBim}(W,V)\xrightarrow{\sim}\operatorname{SBim}(W',V')
\]
by finite sums, grading shifts and retracts. 
\item\label{en:mult} 
Let $b\in\Lambda^\times$. Then we have 
\[ 
 \iota_{b\theta,\underline{s},2i}=b^i\iota_{\theta,\underline{s},2i} \colon 
 T_{\theta}(U_{\underline{s}})_{2i} \simeq U_{\psi(\underline{s}),2i}' . 
\]
If we put 
\[
f_{\theta}
=\iota_{\theta,\underline{t}}\langle 2r\rangle \circ T_{\theta}(f)
\circ\iota_{\theta,\underline{s}}^{-1}
\colon U'_{\psi(\underline{s})}\longrightarrow U'_{\psi(\underline{t})}\langle 2r\rangle 
\]
for $f \colon U_{\underline{s}}\to U_{\underline{t}}\langle 2r\rangle$ with $r \in \mb{Z}$, then we have $f_{b\theta}=b^r f_{\theta}$.  
\item\label{en:Bmatch}
If Assumption~\ref{ass:reflection-faithful-reduction} holds for $V$, then $T_{\theta}(B_w)\simeq B'_{\psi(w)}$.
\item\label{en:Bmatch-normalized}
Suppose that $S$ is finite and $\Lambda$ is a field of characteristic zero.
Assume that for a common extension field $\Omega$ of $\Lambda$ and
$\mathbb{R}$, there are linearly independent families
\[
 \{\alpha_s\}_{s\in S}\subset V_\Omega=V\otimes_\Lambda\Omega, \quad
 \{\alpha_s^\vee\}_{s\in S}\subset V_\Omega^\vee
\]
such that for $s,t\in S$ and $v\in V_\Omega$ we have
\[
 \alpha_t^\vee(\alpha_s)=-2\cos(\pi/m_{st}), \quad
 s(v)=v-\alpha_s^\vee(v)\alpha_s,
\]
where $m_{st}$ is the order of $st$ and $\pi/\infty=0$.
Then, for $w\in W$, we have $\End (B_w)=\Lambda$, and there is a unique isomorphism
\[
 T_{\theta}(B_w)\xrightarrow{\sim}B'_{\psi(w)};\ 
 1\otimes \cdots \otimes 1\longmapsto 1\otimes\cdots\otimes 1 . 
\]
\end{enumerate}
\end{prop}
\begin{proof}
In \ref{en:equiT}, the canonical isomorphism $\iota_{\theta,\underline{s}}$ is obtained 
by applying $\Sym_{\Lambda}(\theta)$ on each factor of \eqref{eq:word-bimodules}. 
The claim \ref{en:mult} follows from the construction. 
The claim \ref{en:Bmatch} follows from the characterization of 
$B_w$ in Proposition~\ref{prop:soergel-indecomposables}. 

We prove \ref{en:Bmatch-normalized}. 
By linear independence of $\{\alpha_s^\vee\}_{s\in S}$, we have a surjection 
\[
 \pi \colon V_{\Omega} \longrightarrow \Omega^S ;\ 
 v\longmapsto(\alpha_s^\vee(v))_{s\in S}.
\]
Take a minimum set $\{e_i \}_{i \in I}$ of 
standard basis vectors of $\Omega^S$, where $I \subset S$, 
so that the image of $\{e_i \}_{i \in I}$ in 
$\Omega^S /\pi (\sum_{s \in S} \Omega \alpha_s)$ is a basis. 
Take a lift $\{\widetilde{e}_i \}_{i \in I}$ of $\{e_i \}_{i \in I}$ under $\pi$. 
Then we can take a family $\{v_j \}_{j \in J}$ of elements of $\ker \pi$ so that $\{\alpha_s\}_{s\in S} \cup \{\widetilde{e}_i \}_{i \in I} \cup \{v_j\}_{j \in J}$ is a basis of $V_{\Omega}$. 
Since $\{\alpha_s^\vee\}_{s\in S}$ take real values on this basis, 
its span $V_{\mathbb{R}}$ over $\mb{R}$ is a $W$-stable real form of $V_\Omega$.

The $W$-representation over $\mb{R}$ generated by 
$\{\alpha_s\}_{s\in S} \cup \{\widetilde{e}_i \}_{i \in I}$ 
is reflection-faithful by \cite[Proposition~2.1]{SoeKLP}. 
Then $V_{\mathbb{R}}$ is reflection-faithful, 
since $W$ fixes $\{v_j\}_{j \in J}$. 
Hence $V$ is also reflection-faithful. 

We write $B_{w,\mathbb{R}}$ for the bimodule constructed from $V_{\mathbb{R}}$ in the same way as $B_w$. 
Then we have $\End (B_{w,\mathbb{R}})=\mathbb{R}$ by
\cite[(2.1)]{ElWiLefSoe}. 
Hence we obtain $\End (B_w)=\Lambda$ 
by Lemma~\ref{lem:soergel-flat-local-base-change}. 
Therefore we can uniquely normalize the isomorphism as stated 
by Proposition~\ref{prop:soergel-indecomposables}. 
\end{proof}

\subsection{Hecke category}\label{sec:geometric-hecke}
Let $G$ be a connected reductive group over an algebraically closed field $k$ with a Borel pair $(B,T)$. 
We write $(W_G,S_G)$ for the Coxeter system of $G$ with respect to $(B,T)$. 
Let $l$ denote the length function of $W_G$. 

Let $\ell$ be a prime different from the characteristic of $k$. 
We put $\Lambda=\overline{\mathbb{Q}}_{\ell}$. 
For an Artin stack $X$ over $k$, we put 
\[
 \operatorname{Shv}_{\mathrm{c}}
 (X,\Lambda)=\varinjlim_{E}
 D^{\mathrm{b}}_{\mathrm{c}}(X,\mathcal{O}_E)[1/\ell] 
\]
where $E$ runs through the finite extensions of $\mathbb{Q}_{\ell}$ in $\overline{\mathbb{Q}}_{\ell}$, and we use the formalism of \cite[\S 7]{LiZHEnhSix} for $D^{\mathrm{b}}_{\mathrm{c}}(X,\mathcal{O}_E)$. 
We put 
\[
L_k =\left( \varprojlim_{n} \mu_{\ell^n}(k) \right)\otimes_{\mb{Z}_{\ell}} \Lambda. 
\]
For $K \in \operatorname{Shv}_{\mathrm{c}}
(X,\Lambda)$ and an integer $j$, we put $K(j)=K \otimes_{\Lambda} L_k^j$. 

We put 
\[
 \mathcal{D}_G=\operatorname{Shv}_{\mathrm{c}}
(\mathsf{B}B\times_{\mathsf{B}G}\mathsf{B}B,\Lambda). 
\]
We put $F_n=(\mathsf{B}B)^{\times_{\mathsf{B}G}(n+1)}$. Let 
\begin{equation}\label{eq:prFnF1}
 p_{ij} \colon F_n \to F_1= \mathsf{B}B\times_{\mathsf{B}G}\mathsf{B}B 
\end{equation}
be the projection to the $(i,j)$-components. 
We define the convolution product by 
\[
K_1*\cdots*K_n=(p_{1,n+1})_*\left(\bigotimes_{i=1}^n p_{i,i+1}^*K_i\right) 
\]
for $K_1, \ldots , K_n \in \mathcal{D}_G$.

For $w\in W_G$, let $F_{1,w}\subset F_1$ be the stratum of relative position $w$, and $\IC_{G,w}$ the IC complex attached to $w$ normalized by 
\begin{equation}\label{eq:normalization}
	\IC_{G,w}|_{F_{1,w}}=\Lambda_{F_{1,w}}[l(w)].
\end{equation}
We normalize the perverse heart $\mathcal{P}_G$ of $\mathcal{D}_G$ so that $\IC_{G,w} \in \mathcal{P}_G$ for $w\in W_G$. 
We simply write $\IC_w$ for $\IC_{G,w}$ when there is no confusion. 
The simple objects of $\mathcal{P}_G$ are given by $\IC_w$ for $w \in W_G$. 

\begin{lem}\label{lem:convss}
If $K_1,K_2 \in \mc{D}_G$ are semisimple complexes, $K_1 * K_2$ is also a semisimple complex. 
\end{lem}
\begin{proof}
	This is proved in the same way as \cite[Lemma~3.3(1)]{LuYuEndHecch}, as remarked in \cite[\S1.4]{LuYuEndHecch}. 
\end{proof}

For $s\in S_G$, let $P_s$ be its minimal parabolic. 
For $\underline{s}=(s_1,\ldots,s_n) \in \mathrm{Ex}(S_G)$, we put 
\[
 \mathcal{Z}_{\underline{s}}
 =\mathsf{B}B\times_{\mathsf{B}P_{s_1}}\mathsf{B}B
  \times_{\mathsf{B}P_{s_2}}\cdots\times_{\mathsf{B}P_{s_n}}\mathsf{B}B.
\]
Let 
\begin{equation}\label{eq:piZF}
\pi_{\underline{s}}\colon\mathcal{Z}_{\underline{s}}\to F_1 
\end{equation}
be the morphism given by the first and last projections. 
We put $C_{\underline{s}}=(\pi_{\underline{s}})_*\Lambda$.

\begin{lem}\label{lem:BS-concat}
For $\underline{s}, \underline{t} \in \mathrm{Ex}(S_G)$, there is a canonical identification
\begin{equation}\label{eq:BS-concat}
 C_{\underline{s}}*C_{\underline{t}}\cong C_{\underline{s}\underline{t}}.
\end{equation}
\end{lem}
\begin{proof}
Let $q\colon \mathcal{Z}_{\underline{s}\underline{t}}\to F_2$ 
be the pullback of $\pi_{\underline{s}}\times\pi_{\underline{t}}$ along $(p_{12},p_{23})$. 
Then we have 
$p_{12}^*C_{\underline{s}}\otimes p_{23}^*C_{\underline{t}}\simeq q_*\Lambda$. 
Taking the pushforward of this along $p_{13}$, we obtain the claim. 
\end{proof}

\begin{lem}\label{lem:generate}
For a reduced expression $\underline{s}$ of $w$, we have 
\begin{equation*}
	C_{\underline{s}} \simeq \IC_w[-l(w)] \oplus \bigoplus_{x <w, \, i \in \mathbb{Z}} 
	\IC_x[-i]^{n_{x,i}} 
\end{equation*}
for some nonnegative integers $n_{x,i}$. 
The objects $C_{\underline{s}}$ generate $\mathcal{D}_G$ under finite sums,
shifts and cofibres.
\end{lem}
\begin{proof}
By Lemma \ref{lem:convss} and Lemma \ref{lem:BS-concat}, 
$C_{\underline{s}}$ is semisimple. 
The indecomposable direct summands of $C_{\underline{s}}$ are shifts of $\IC_x$ with $x \leq w$, 
since the image of $\pi_{\underline{s}}$ is $\overline{F}_{1,w}$. 
The restriction of 
$C_{\underline{s}}$ to $F_{1,w}$ is $\Lambda$,  
since $\pi_{\underline{s}}$ is an isomorphism over $F_{1,w}$. 
Hence the first claim holds. The second claim follows from the first claim. 
\end{proof}

Let 
$\mathscr{H}_G^{\mathrm{ss}}=\operatorname{add}\{\IC_w[n] \mid w\in W_G,\ n\in\mathbb{Z}\}$. 
This is closed under the convolution by 
Lemma~\ref{lem:convss}.

We put $V_G=X^*(T)\otimes_{\mathbb{Z}} \Lambda$. 
Then we have 
\begin{equation}\label{eq:tate-polynomial}
 R_G=H^{\bullet}(\mathsf{B}B,\Lambda)\simeq\Sym(V_G(-1)). 
\end{equation}
We have the functor 
\begin{equation}\label{eq:hypcoh}
 H^{\bullet}(F_1,-) \colon \mathscr{H}_G^{\mathrm{ss}} \to \operatorname{Bimod}^{\gr}(R_G) , 
\end{equation}
where the $R_G$-bimodule structure on 
$H^{\bullet}(F_1,K)$ is given by two projections 
$F_1\rightrightarrows\mathsf{B}B$. 
We note that $V_G(-1)$ is a 
reflection-faithful representation of $W_G$. 
We put 
\[
\mathscr{S}_G=\operatorname{SBim}(W_G,V_G(-1)). 
\]
We have the canonical isomorphism 
\begin{equation}\label{eq:susp}
 H^{\bullet}(F_1,K[1]) 
\simeq 
 H^{\bullet}(F_1,K)\langle1\rangle. 
\end{equation}

\begin{prop}\label{prop:semisimple-realization}
\setlength{\emergencystretch}{1em}
The functor \eqref{eq:hypcoh} induces 
a $\Lambda$-linear monoidal equivalence
\[
 \mathsf{H}_G \colon \mathscr{H}_G^{\mathrm{ss}}\xrightarrow{\sim}\mathscr{S}_G.
\]
For $w \in W_G$, we have $\psi_w \colon \mathsf{H}_G(\IC_w)\simeq B_w$ 
normalized so that 
under the isomorphism 
$B_w\langle-l(w)\rangle \simeq \mathsf{H}_G(\IC_w[-l(w)])$ given by $\psi_w$ and \eqref{eq:susp}, 
the element $1\otimes\cdots\otimes1 \in U_{\underline{s}}$ corresponds to the class in $\mathsf{H}_G(\IC_w[-l(w)])$ that restricts to $1$ on $F_{1,w}$, where $\underline{s}$ is the reduced expression of $w$ 
used in the definition of $B_w$. 
\end{prop}
\begin{proof}
The monoidality and full faithfulness of \eqref{eq:hypcoh} 
is proved in the same way as  
\cite[Corollary~7.8, Theorem~7.9]{LuYuEndHecch}, as remarked in  \cite[\S1.4]{LuYuEndHecch} (\cf \cite[Erweiterungssatz~17]{SoeKatO}). 

By the relative K\"{u}nneth formula, we have  
\begin{equation}\label{eq:word-hypercohomology}
 \begin{aligned}
 U_{\underline{s}} &\stackrel{\sim}{\longrightarrow} H^{\bullet}(\mathcal{Z}_{\underline{s}},\Lambda) \simeq \mathsf{H}_G(C_{\underline{s}}),\\
 r_1\otimes\cdots\otimes r_{n+1}
 &\longmapsto p_1^*r_1\smile \cdots\smile p_{n+1}^*r_{n+1}, 
 \end{aligned}
\end{equation}
where $p_i$ is the projection to the $i$-th factor. 
By Lemma~\ref{lem:generate} and \eqref{eq:word-hypercohomology}, $\mathsf{H}_G$ is well-defined. Moreover, it is essentially surjective by \eqref{eq:word-hypercohomology} and the full faithfulness. 
The image of $1\otimes\cdots\otimes1 \in U_{\underline{s}}$ under  \eqref{eq:word-hypercohomology} 
restricts to $1$ on $F_{1,w}$. 
Hence, we can take $\psi_w$ as in the claim by  Proposition~\ref{prop:soergel-indecomposables} and Lemma~\ref{lem:generate}. 
\end{proof}

\section{Truncated Hecke category}\label{sec:cells}
\subsection{Constructible version}\label{ssec:trconv}
Let $\mathcal{H}(W_G)$ be the Hecke algebra of $W_G$ over $\mathbb{Z}[v,v^{-1}]$, 
and let $b_w$ denote the Kazhdan--Lusztig basis element for $w$
given by \cite[(1.1.c)]{KaLuRepCox}. 
The trivial-monodromy case of \cite[Corollary~4.2.5]{MaSpCS} gives the ring isomorphism
\begin{equation}\label{eq:hecke-character}
 K_0^\oplus(\mathscr{H}_G^{\mathrm{ss}})\xrightarrow{\sim}\mathcal{H}(W_G); \  [\IC_w[n]]\longmapsto v^n b_w.
\end{equation}

For $x,y,z\in W_G$, put 
\begin{equation}
M^z_{x,y}(i)=\Hom(\IC_z,{}^{\mathrm{p}}\!H^i(\IC_x*\IC_y)).
\end{equation}
We put 
\begin{equation}
h^z_{x,y}(v)=\sum_i\dim_{\Lambda} M^z_{x,y}(i)\,v^{-i}. 
\end{equation}
Then we have 
\[
 b_xb_y=\sum_z h^z_{x,y}(v)b_z
\]
by \eqref{eq:hecke-character}. By bar invariance of the Kazhdan--Lusztig basis element, we have 
\begin{equation}\label{eq:barinv}
 h^z_{x,y}(v)=h^z_{x,y}(v^{-1}).
\end{equation} 
We put 
\[ 
a(z)=\max_{x,y}\deg h^z_{x,y}. 
\]
This definition is compatible with the one in 
\cite[\S2.1]{LusCellAff} by \eqref{eq:barinv} and \cite[Proposition 2.2]{LusCellAff}. 
By Lemma~\ref{lem:convss} and \eqref{eq:barinv}, we have 
\begin{equation}\label{eq:convolution-decomposition}
	\IC_x*\IC_y \simeq 
	\bigoplus_{z \in W_G} \bigoplus_{-a(z) \leq i \leq a(z)} \IC_z[-i]\otimes_{\Lambda} M^z_{x,y}(i). 
\end{equation}
The $a$-function is constant on two-sided cells 
by \cite[Theorem~5.4]{LusCellAff}. 
We fix a two-sided cell $c$ and put $a=a(c)$. 
For $x \in W_G$, we write $x<_{LR}c$ if 
$x<_{LR}w$ for some $w \in c$ in the sense of \cite[\S 4.2]{LusCellAff}.

Let $\mathscr{A}_c$ be the full additive subcategory of 
$\mathscr{H}_G^{\mathrm{ss}}$ 
generated by $\IC_v[n]$ for 
$v<_{LR}c$, $n\in\mathbb{Z}$, and $\IC_w[n]$ for $w\in c$, 
$n\ge a$. 
We put $\mathscr{N}_c=\mathscr{A}_c[1]$ and 
$\mathscr{Q}_c=\mathscr{A}_c/\mathscr{N}_c$. 
Let 
$q_c \colon \mathscr{A}_c\to\mathscr{Q}_c$ be the quotient functor. 

\begin{lem}\label{lem:Acstable}
The subcategory $\mathscr{A}_c$ of 
$\mathscr{H}_G^{\mathrm{ss}}$ is stable under the convolution. 
Moreover, $\mathscr{N}_c \subset \mathscr{A}_c$ is a two-sided ideal. 
\end{lem}
\begin{proof}
This follows from \eqref{eq:convolution-decomposition}. 
\end{proof}

By Lemma \ref{lem:Acstable}, 
the convolution on $\mathscr{H}_G^{\mathrm{ss}}$ induces associative products on $\mathscr{A}_c$ and $\mathscr{Q}_c$. 
We put $\mathcal{C}_{G,c}=\operatorname{add}\{\IC_w \mid w\in c\}$. 
For a semisimple object $P \in \mathcal{P}_G$, we write $P^c$ for its $c$-isotypic direct summand. 
We have the equivalence 
\[
 Q_c \colon \mathcal{C}_{G,c}\simeq\mathscr{Q}_c ; \ 
 X\mapsto q_c(X[a]) 
\]
with quasi-inverse induced by
$P_c(K)=({}^{\mathrm{p}}\!H^{-a}K)^c$. 
For $X,Y\in\mathcal{C}_{G,c}$, we put 
\begin{equation}\label{eq:truncated-product}
 X\bullet Y = \bigl({}^{\mathrm{p}}\!H^a(X*Y)\bigr)^c 
\end{equation}
(\cf \cite[\S2]{LusCellAffTens}). 
Applying $P_c$ to 
\begin{equation}\label{eq:cell-shifts}
 X[a]*Y[a]\xrightarrow{\sim}(X*Y[a])[a]\xrightarrow{\sim}(X*Y)[2a],
\end{equation}
we obtain a natural isomorphism $P_c(X[a]*Y[a])\xrightarrow{\sim}X\bullet Y$. By this, we obtain 
an associator $\alpha_{G,c}$ for $\bullet$ from the monoidal structure on 
$\mathscr{Q}_c$. 

We define the ring $J_c$ with basis $\{t_w \}_{w \in c}$ as in 
\cite[3.1]{LusCellAffII}. 
For $x,y,z \in c$, the constant term of $v^ah^z_{x,y}$ is both $\dim_{\Lambda} M^z_{x,y}(a)$ and the coefficient of $t_z$ in $t_x t_y$ by 
\cite[1.1(e) and 2.3(a)]{LusCellAffII}. 
Thus we have the ring isomorphism 
\begin{equation}\label{eq:KCJc}
K_0^\oplus(\mathcal{C}_{G,c}) \xrightarrow{\sim} J_c ; \ 
[\IC_w] \mapsto t_w . 
\end{equation}
We put $\mathscr{D}_c=\mathscr{D} \cap c$, where $\mathscr{D}$ is defined as in \cite[1.3]{LusCellAffII}. 
Then we have 
$1_{J_c}=\sum_{d \in \mathscr{D}_c}t_d$ by \cite[3.1]{LusCellAffII}.

\begin{lem}\label{lem:tdprod}
Let $d,d' \in \mathscr{D}_c$. 
Then $t_d t_{d'}=\delta_{d d'}t_d$. 
In particular, $\dim M_{d,d}^d(a)=1$. 
\end{lem}
\begin{proof}
By $t_d1_{J_c}=t_d$, 
we see that $t_d t_{d'}$ is $t_d$ or $0$.  
On the other hand, 
by $1_{J_c} t_{d'}=t_{d'}$, 
we see that $t_d t_{d'}$ is $t_{d'}$ or $0$. 
Therefore $t_d t_{d'}=\delta_{d d'}t_d$. 
\end{proof}

We put
\begin{equation}\label{eq:cell-unit}
 U_{G,c}=\bigoplus_{d\in\mathscr{D}_c}\IC_d\otimes_{\Lambda} \bigl(M^d_{d,d}(a)\bigr)^\vee.
\end{equation}
By Lemma \ref{lem:tdprod}, we have a natural isomorphism 
$\IC_d\bullet\IC_d\simeq\IC_d\otimes_{\Lambda} M^d_{d,d}(a)$. 
This gives 
$\mu \colon U_{G,c}\bullet U_{G,c}\xrightarrow{\sim}U_{G,c}$. 
Then we have 
\begin{equation}\label{eq:UUXtoUX}
 U_{G,c}\bullet (U_{G,c} \bullet X) \simeq  (U_{G,c}\bullet U_{G,c}) \bullet X 
 \xrightarrow{\mu \bullet \id_X} U_{G,c} \bullet X.  
\end{equation}
The functor 
\begin{equation}
 U_{G,c} \mathbin{\bullet} - \colon \mathcal{C}_{G,c} \to \mathcal{C}_{G,c} 
\end{equation}
is fully faithful, since $[U_{G,c}]$ corresponds to $1_{J_c}$ under \eqref{eq:KCJc}. Hence we obtain 
\begin{equation}\label{eq:UXtoX}
	\lambda_X \colon U_{G,c} \bullet X 
	\xrightarrow{\sim} X 
\end{equation}
from \eqref{eq:UUXtoUX}. 
Similarly, we can construct 
\begin{equation}\label{eq:XUtoX}
	\rho_X \colon X \bullet U_{G,c}  
	\xrightarrow{\sim} X . 
\end{equation}
These make $U_{G,c}$ the unit object. 

\subsection{Soergel version}\label{sec:graded-cell-comparison}
We define 
\[
 q_c^{\mathrm{S}}\colon \mathscr{A}_c^{\mathrm{S}}
 \longrightarrow \mathscr{Q}_c^{\mathrm{S}}
   =\mathscr{A}_c^{\mathrm{S}}/\mathscr{N}_c^{\mathrm{S}}
\]
as in Section \ref{ssec:trconv}, replacing $\IC_w[n]$ by $B_w \langle n \rangle$. 
By Proposition~\ref{prop:semisimple-realization} and Lemma \ref{lem:Acstable}, 
the tensor product induces a monoidal structure on 
$\mathscr{Q}_c^{\mathrm{S}}$. 

We put $\mathcal{C}_{G,c}^{\mathrm{S}}=\operatorname{add}\{B_w \mid w\in c\}$. 
For an object $P \in \mathscr{S}_G$ which is isomorphic to a finite direct sum of $B_w$ for $w \in W_G$, we write $P^c$ for its canonical $c$-isotypic direct summand. 
We have the equivalence  
\[
 Q_c^{\mathrm{S}} \colon  \mathcal{C}_{G,c}^{\mathrm{S}}\simeq\mathscr{Q}_c^{\mathrm{S}};\ 
 M \mapsto q_c^{\mathrm{S}}(M\langle a\rangle) 
\]
with quasi-inverse induced by
$P_c^{\mathrm{S}}(K)=\bigl(H^{-a}_{\mathrm{perv}}(K)\bigr)^c$, where $H^i_{\mathrm{perv}}$
denotes perverse cohomology of graded bimodules \cite[\S2.3]{ElWiLefSoe}.
For $M,N \in \mathcal{C}_{G,c}^{\mathrm{S}}$, we put 
\[
 M\mathbin{\bullet^{\mathrm{S}}}N
=\bigl(H^a_{\mathrm{perv}}(M\otimes_{R_G} N)\bigr)^c.
\]
Applying $P_c^{\mathrm{S}}$ to 
\[
 M\langle a\rangle\otimes_{R_G} N\langle a\rangle
   \xrightarrow{\sim}(M\otimes_{R_G} N)\langle 2a\rangle , 
\]
we obtain a natural isomorphism 
$P_c^{\mathrm{S}}(M\langle a\rangle\otimes_{R_G} N\langle a\rangle )  \xrightarrow{\sim}  M\mathbin{\bullet^{\mathrm{S}}}N$. 
By this, we obtain an associator $\alpha_{G,c}^{\mathrm{S}}$ for $\bullet^{\mathrm{S}}$ from the monoidal structure on  $\mathscr{Q}_c^{\mathrm{S}}$. 
We put 
\begin{equation}
	U_{G,c}^{\mathrm{S}}=\bigoplus_{d\in\mathscr{D}_c}B_d\otimes_{\Lambda} \bigl(M^d_{d,d}(a)\bigr)^\vee. 
\end{equation}

The functor $\mathsf{H}_G$ induces the 
monoidal equivalence 
$\mathsf{H}_G^{\mathscr{Q}_c} \colon  \mathscr{Q}_c\simeq\mathscr{Q}_c^{\mathrm{S}}$. 
We put 
\[
 \mathsf{H}_{G,c} = P_c^{\mathrm{S}} \circ \mathsf{H}_G^{\mathscr{Q}_c}\circ Q_c 
 \colon \mathcal{C}_{G,c} \to \mathcal{C}_{G,c}^{\mathrm{S}}. 
\]
This gives a monoidal equivalence
\begin{equation}
(\mathcal{C}_{G,c},\bullet,\alpha_{G,c},U_{G,c})
\xrightarrow{\ \mathsf{H}_{G,c}\ }
(\mathcal{C}_{G,c}^{\mathrm{S}},\bullet^{\mathrm{S}},
\alpha_{G,c}^{\mathrm{S}},U_{G,c}^{\mathrm{S}}). 
\end{equation}
We note that there is a natural isomorphism 
$\mathsf{H}_{G,c}(X)\simeq\mathsf{H}_G(X)$. 

\begin{lem}\label{lem:graded-cell-comparison}
We define $\phi^0_{X,Y}$ as 
\begin{align*}
\mathsf{H}_{G,c}(X)\bullet^{\mathrm{S}}\mathsf{H}_{G,c}(Y)
&\simeq \bigl(H^a_{\mathrm{perv}}(\mathsf{H}_G(X)\otimes_{R_G}\mathsf{H}_G(Y))\bigr)^c \\ 
&\xrightarrow{(H^a_{\mathrm{perv}}(\phi_{X,Y}^{\mathsf{H}_G}))^c} \bigl(H^a_{\mathrm{perv}}(\mathsf{H}_G(X*Y))\bigr)^c \simeq \mathsf{H}_{G,c}(X\bullet Y).
\end{align*}
Then we have 
\begin{equation}\label{eq:graded-cell-tensorator}
 \phi_{\IC_x,Y}^{\mathsf{H}_{G,c}}=(-1)^{l(x)a }\phi^0_{\IC_x,Y}
\end{equation}
for $x\in c$. 
\end{lem}
\begin{proof}
Let $X,Y \in \mathcal{C}_{G,c}$. 
The tensorator $\phi_{X,Y}^{\mathsf{H}_{G,c}}$ is the composite
\[
\begin{aligned}
 \mathsf{H}_{G,c}(X)\bullet^{\mathrm{S}}\mathsf{H}_{G,c}(Y)
 &\simeq 
 P_c^{\mathrm{S}}\bigl(\mathsf{H}_G(X[a])\otimes_{R_G}\mathsf{H}_G(Y[a])\bigr)\\
 &\xrightarrow{P_c^{\mathrm{S}}(\phi_{X[a],Y[a]}^{\mathsf{H}_G})}
 P_c^{\mathrm{S}}\bigl(\mathsf{H}_G(X[a]*Y[a])\bigr)
 \simeq \mathsf{H}_{G,c}(X\bullet Y).
\end{aligned}
\]
Comparing the cup products via \eqref{eq:cell-shifts}, the right shift by $a$ contributes the sign $(-1)^{a\deg m}$ for homogeneous $m\in\mathsf{H}_G(X)$ as in \cite[Exp.~XVII, 1.1.10.1]{SGA4-3}. 
Any homogeneous element of $B_x$ has a degree of parity $l(x)$. 
Hence the claim follows. 
\end{proof}

\subsection{Equivalence of truncated convolution categories}\label{ssec:Eqtru}
We equip the derived group $G^{\mathrm{der}}$ with the Borel pair
$T\cap G^{\mathrm{der}}\subset B\cap G^{\mathrm{der}}$ 
and identify the Weyl group with $W_G$. 
We note that 
\begin{equation}\label{eq:Cartan-coxeter}
V_{G^{\mathrm{der}}} \simeq V_{G}/ V_{G}^{W_G}.  
\end{equation}
The pullback functor 
$r_G \colon \mathcal{D}_G\to\mathcal{D}_{G^{\mathrm{der}}}$ 
is monoidal, and induces 
a monoidal equivalence $r_{G,c} \colon \mathcal{C}_{G,c}\to\mathcal{C}_{G^{\mathrm{der}},c}$. 
We put 
\begin{equation}
S_{G,c}=\mathsf{H}_{G^{\mathrm{der}},c} \circ r_{G,c} \colon 
\mathcal{C}_{G,c} \to \mathcal{C}_{G^{\mathrm{der}},c}^{\mathrm{S}}. 
\end{equation}
On the other hand, 
$R_{G^{\mathrm{der}}}\otimes_{R_G}-$ 
gives a monoidal equivalence $r_{G,c}^{\mathrm{S}} \colon \mathcal{C}_{G,c}^{\mathrm{S}} \to\mathcal{C}_{G^{\mathrm{der}},c}^{\mathrm{S}}$. 
We have a natural isomorphism 
\begin{equation}\label{eq:rHSGc}
r_{G,c}^{\mathrm{S}} \circ \mathsf{H}_{G,c}\simeq S_{G,c}. 
\end{equation}

Let $k'$ be an algebraically closed field of characteristic different from $\ell$. 
Let $G'$ be a connected reductive algebraic group over  $k'$ with an
isomorphism $\psi \colon (W_G,S_G)\simeq(W_{G'},S_{G'})$ of Coxeter systems. 
By \cite[\S2.1, Proposition]{HumRefCox}, 
there is a $\psi$-equivariant isomorphism 
$V_{G^{\mathrm{der}}}\simeq V_{G'^{\mathrm{der}}}$. 
We put $c'=\psi(c)$. 

\begin{thm}\label{thm:independent-cells}
We choose a $\psi$-equivariant isomorphism 
$\theta \colon V_{G^{\mathrm{der}}}\otimes_{\Lambda} L_k^{-1}
\xrightarrow{\sim}V_{G'^{\mathrm{der}}}\otimes_{\Lambda} L_{k'}^{-1}$. 
This determines a $\Lambda$-linear monoidal equivalence
\[
 F_{\theta,c} \colon
 \mathcal{C}_{G,c}
 \xrightarrow{\sim}
 \mathcal{C}_{G',c'}
\]
with a monoidal natural isomorphism
\begin{equation}\label{eq:cell-specialization-comparison}
 \beta_{\theta} \colon S_{G',c'}\circ F_{\theta,c}
 \xrightarrow{\sim}T_{\theta,c} \circ S_{G,c},
\end{equation}
where 
$T_{\theta,c} \colon \mathcal{C}_{G^{\mathrm{der}},c}^{\mathrm{S}} \to \mathcal{C}_{G'^{\mathrm{der}},c'}^{\mathrm{S}}$ is the monoidal equivalence induced by $T_{\theta}$ 
in Proposition \ref{prop:cartan-transport}. 

Let $\vartheta \colon V_G\otimes_{\Lambda} L_k^{-1}
\xrightarrow{\sim}V_{G'}\otimes_{\Lambda} L_{k'}^{-1}$ be a $\psi$-equivariant
isomorphism inducing $\theta$. 
We put $F_{\vartheta}^{\mathrm{ss}}=\mathsf{H}_{G'}^{-1}\circ T_{\vartheta}\circ \mathsf{H}_G \colon \mathscr{H}_G^{\mathrm{ss}} \to \mathscr{H}_{G'}^{\mathrm{ss}}$. 
This induces 
a $\Lambda$-linear monoidal equivalence
\[
F_{\vartheta,c}^{\mathrm{ss}} \colon
\mathcal{C}_{G,c}
\xrightarrow{\sim}
\mathcal{C}_{G',c'}
\]
with a monoidal natural isomorphism
\begin{equation}
	\beta_{\vartheta} \colon S_{G',c'}\circ F_{\vartheta,c}^{\mathrm{ss}}
	\xrightarrow{\sim}T_{\theta,c} \circ S_{G,c}. 
\end{equation}
Then there is a unique monoidal isomorphism between 
$(F_{\theta,c},\beta_{\theta})$ and 
$(F_{\vartheta,c}^{\mathrm{ss}},\beta_{\vartheta})$. Moreover, for $X,Y \in \mathcal{C}_{G,c}$, we have  
\[
\phi^{F_{\vartheta,c}^{\mathrm{ss}}}_{X,Y}
=\bigl({}^{\mathrm{p}}\!H^a(\phi^{F_{\vartheta}^{\mathrm{ss}}}_{X,Y})\bigr)^{c'} 
\] 
under the natural identifications 
\[
F_{\vartheta,c}^{\mathrm{ss}}(X) \bullet F_{\vartheta,c}^{\mathrm{ss}}(Y) \simeq F_{\vartheta}^{\mathrm{ss}}(X) \bullet F_{\vartheta}^{\mathrm{ss}}(Y),\quad
\bigl({}^{\mathrm{p}}\!H^a(F_{\vartheta}^{\mathrm{ss}}(X*Y))\bigr)^{c'}
\simeq F_{\vartheta,c}^{\mathrm{ss}}(X\bullet Y). 
\]
\end{thm}
\begin{proof}
We put 
$F_{\theta,c}=S_{G',c'}^{-1}\circ 
T_{\theta,c} \circ S_{G,c}$. 
The counit $S_{G',c'} \circ S_{G',c'}^{-1} \xrightarrow{\sim} \id$ 
induces 
$\beta_{\theta}$. 

Suppose $\vartheta$ is given. Then 
$F_{\vartheta}^{\mathrm{ss}}$ 
induces $\overline{F}_{\vartheta}^{\mathrm{ss}} \colon \mathscr{Q}_c \simeq \mathscr{Q}_{c'}$. 
We put 
\[
 F_{\vartheta,c}^{\mathrm{ss}}= P_{c'} \circ  \overline{F}_{\vartheta}^{\mathrm{ss}} \circ Q_c . 
\]
By the monoidal isomorphism $\mathsf{H}_{G'} \circ F_{\vartheta}^{\mathrm{ss}}\simeq T_{\vartheta}\circ \mathsf{H}_G$,  we obtain 
\begin{equation}\label{eq:ss-cell-comparison}
 \mathsf{H}_{G',c'}\circ F_{\vartheta,c}^{\mathrm{ss}} \simeq T_{\vartheta,c} \circ \mathsf{H}_{G,c}, 
\end{equation}
where 
$T_{\vartheta,c} \colon \mathcal{C}_{G,c}^{\mathrm{S}} \to \mathcal{C}_{G',c'}^{\mathrm{S}}$ is the monoidal equivalence induced by $T_{\vartheta}$ 
in Proposition \ref{prop:cartan-transport}. 
As $\vartheta$ induces $\theta$, we have 
\begin{equation}\label{eq:rTTr}
r_{G',c'}^{\mathrm{S}} \circ T_{\vartheta,c} \simeq T_{\theta,c} \circ r_{G,c}^{\mathrm{S}}. 
\end{equation} 
Applying $r_{G',c'}^{\mathrm{S}}$ to \eqref{eq:ss-cell-comparison}, we obtain $\beta_{\vartheta}$ using \eqref{eq:rHSGc} and \eqref{eq:rTTr}. 
The unique monoidal isomorphism between 
$(F_{\theta,c},\beta_{\theta})$ and 
$(F_{\vartheta,c}^{\mathrm{ss}},\beta_{\vartheta})$ is obtained from 
$\beta_{\vartheta}^{-1}\circ\beta_{\theta}$ 
by th full faithfulness of $S_{G',c'}$. 

The last claim on the tensorator follows from 
\eqref{eq:graded-cell-tensorator}, 
because $a(c)=a(c')$ and $l(\psi(x))=l(x)$ for $x \in c$. 
\end{proof}

\begin{prop}\label{prop:cell-tate-line}
We fix a $\psi$-equivariant isomorphism 
$f \colon V_{G^{\mathrm{der}}}\xrightarrow{\sim}V_{G'^{\mathrm{der}}}$. Let $\tau_1,\tau_2 \colon L_k^{-1} \xrightarrow{\sim} L_{k'}^{-1}$ be 
isomorphisms, with $\tau_2=u\tau_1$ for $u\in\Lambda^\times$. 
For $i=1,2$, 
we put $\theta_i=f\otimes \tau_i$. 

For $\lambda\in\Lambda^\times$ with $\lambda^2=u$, there is a monoidal
natural isomorphism $\eta_{\lambda} \colon F_{\theta_1,c} \xrightarrow{\sim} F_{\theta_2,c}$. Moreover, for $w\in c$, 
under the identification 
\begin{align} 
 F_{\theta_i,c}(\IC_{G,w}) &\simeq (S_{G',c'}^{-1} \circ T_{\theta_i,c} \circ S_{G,c})(\IC_{G,w}) \\ 
 &\simeq (S_{G',c'}^{-1} \circ T_{\theta_i,c})(B_w) 
 \simeq S_{G',c'}^{-1}(B'_{\psi(w)}) \simeq \IC_{G',\psi(w)} 
\end{align}
via $\beta_{\theta_i}$ and the normalized isomorphisms in 
Proposition~\ref{prop:semisimple-realization} and 
Proposition~\ref{prop:cartan-transport}\ref{en:Bmatch-normalized}, 
$\eta_{\lambda}$ induces the multiplication by $\lambda^{l(w)+a}$ on $\IC_{G',\psi(w)}$. 
\end{prop}
\begin{proof}
For $M\in\mathscr{S}_{G^{\mathrm{der}}}$, we define a morphism 
$D_{\lambda,M}\colon T_{\theta_1}(M)\xrightarrow{\sim}T_{\theta_2}(M)$
of bimodules by $m \mapsto\lambda^{-j}m$ for $m \in M_j$. 
This induces $D_{\lambda,c}\colon T_{\theta_1,c} \xrightarrow{\sim} T_{\theta_2,c}$. 
By \eqref{eq:cell-specialization-comparison} and full faithfulness of
$S_{G',c'}$, we obtain a unique monoidal natural isomorphism  $\eta_{\lambda}$ satisfying 
\[
 S_{G',c'}((\eta_{\lambda})_X) 
 =\beta_{\theta_2,X}^{-1}\circ (D_{\lambda,c})_{S_{G,c}(X)}\circ\beta_{\theta_1,X}
\]
for $X \in \mathcal{C}_{G,c}$. 
We note that $(D_{\lambda,c})_{B_w}$ acts by  $\lambda^{l(w)+a}$ since 
$1 \otimes \cdots \otimes 1$ in the representative $B_w\langle a\rangle$ of $Q_c^{\mathrm{S}}(B_w)$ has degree $-l(w)-a$. Hence the claim follows. 
\end{proof}

\section{Derived Hecke category}\label{sec:graded}

\subsection{Stable envelopes and weight splitting}\label{sec:stable-envelope}
In this subsection, let $\Lambda$ be an arbitrary commutative ring. 
Let $D(\Lambda)$ be the unbounded derived $\infty$-category of $\Lambda$-modules.
For a $D(\Lambda)$-enriched category $\mathcal{C}$ and $X,Y\in\mathcal{C}$,
we write $\Hom_{\mathcal{C}}(X,Y)\in D(\Lambda)$ for the enriched mapping
object. We reserve $\Map_{\mathcal{C}}(X,Y)$ for the mapping
space in the underlying $\infty$-category.

Let $\mathcal{A}$ be 
a small $D(\Lambda)$-enriched category. 
We put
\[
 \mathcal{P}_{\Lambda}(\mathcal{A})=\Fun_{D(\Lambda)}(\mathcal{A}^{\mathrm{op}},D(\Lambda)).
\]
For $x \in \mathcal{A}$, we put 
$h_x=\Hom_{\mathcal{A}}(-,x) \in \mathcal{P}_{\Lambda}(\mathcal{A})$.  
We write 
\[
 Y_{\mathcal{A}} \colon \mathcal{A} \to \mathcal{P}_{\Lambda}(\mathcal{A});\ 
 x \mapsto h_x 
\]
for the enriched Yoneda embedding. 
By \cite[Proposition~6.2.7]{HinYoneda}, we have a natural equivalence
\begin{equation}\label{eq:enriched-yoneda}
	\Hom_{\mathcal{P}_{\Lambda}(\mathcal{A})}(h_x,M)\simeq M(x) 
\end{equation}
for $x\in\mathcal{A}$ and $M \in \mathcal{P}_{\Lambda}(\mathcal{A})$. 
The following is a $\Lambda$-linear refinement of the spectral construction
in \cite[Example~8.5]{HeiEnrWeak}.

\begin{defn}
The stable envelope $\Stab_{\Lambda}(\mathcal{A})$ 
of $\mathcal{A}$ 
is the smallest stable full subcategory of $\mathcal{P}_{\Lambda}(\mathcal{A})$ containing the image of $Y_{\mathcal{A}}$. 
\end{defn}

We write 
\[
 y_{\mathcal{A}} \colon \mathcal{A} \to \Stab_{\Lambda}(\mathcal{A});\ 
 x \mapsto h_x . 
\]

We write $\Cat_{D(\Lambda)}$ for the symmetric monoidal
$\infty$-category of small $D(\Lambda)$-enriched categories
given by \cite[Corollary~5.7.12]{GeHaEnrInfty}. 
Let $\Alg(\Cat_{D(\Lambda)})$ denote the
$\infty$-category of unital associative algebra objects in
$\Cat_{D(\Lambda)}$. 

The following definition is a $\Lambda$-linear version of 
\cite[Definition~8.2]{HeiEnrWeak}. 

\begin{defn}
A small stable $\Lambda$-linear $\infty$-category means a small 
$D(\Lambda)$-enriched category $\mathcal{C}$ whose underlying $\infty$-category
is stable and 
\[
 \Hom_{\mathcal{C}}(-,-)\colon\mathcal{C}^{\mathrm{op}}\times\mathcal{C}
 \longrightarrow D(\Lambda)
\]
is exact in each variable. 
A $\Lambda$-linear functor means a $D(\Lambda)$-enriched functor. 
\end{defn}

Let $\Alg(\Cat_{D(\Lambda)})^{\mathrm{st}}$ 
denote the full $\infty$-subcategory of 
$\Alg(\Cat_{D(\Lambda)})$ consisting of the objects
whose underlying $D(\Lambda)$-enriched categories are stable $\Lambda$-linear
$\infty$-categories. 

\begin{rem}
By \cite[Lemma~8.18(1)]{HeiEnrWeak}, every $\Lambda$-linear 
functor between stable $\Lambda$-linear $\infty$-categories is exact.
In particular, the tensor product on  $\mathcal{C} \in \Alg(\Cat_{D(\Lambda)})^{\mathrm{st}}$ 
is exact in each variable. 
\end{rem}

Let $\mathcal{A} \in \Alg(\Cat_{D(\Lambda)})$. 
Let $\star$ denote the Day convolution on $\mathcal{P}_{\Lambda}(\mathcal{A})$ 
defined in \cite[8.3.3]{HinColDay}. 
By \cite[Proposition~8.4.3]{HinColDay}, 
$Y_{\mathcal{A}}$ is monoidal. 
Hence, for each $x\in\mathcal{A}$, the functor $h_x\star(-)$ 
preserves $\Stab_{\Lambda}(\mathcal{A})$. 
Moreover, this implies that 
$\Stab_{\Lambda}(\mathcal{A})$ is stable under $\star$. 
With respect to this monoidal structure, 
$y_{\mathcal{A}}$ is monoidal. 

\begin{lem}\label{lem:monoidal-stable-envelope}
Let $\mathcal{A} \in \Alg(\Cat_{D(\Lambda)})$ and
$\mathcal{C}\in\Alg(\Cat_{D(\Lambda)})^{\mathrm{st}}$.
Let $F\colon\mathcal{A}\to\mathcal{C}$ be a monoidal enriched functor. 

\begin{enumerate}
\item\label{en:stable-extension}
The composite $Y_{\mathcal{C}}\circ F$ extends along $Y_{\mathcal{A}}$, uniquely up
to contractible choice, to a colimit-preserving $\Lambda$-linear 
monoidal functor
\[
 F_!\colon\mathcal{P}_{\Lambda}(\mathcal{A})\longrightarrow
 \mathcal{P}_{\Lambda}(\mathcal{C}). 
\]
This induces an exact $\Lambda$-linear monoidal functor 
\[
 \overline{F}\colon\Stab_{\Lambda}(\mathcal{A})\to\mathcal{C}
\]
with $Y_{\mathcal{C}} \circ \overline{F} \simeq F_!|_{\Stab_{\Lambda}(\mathcal{A})}$. 
\item\label{en:stable-equivalence}
If $F$ is fully faithful and its image generates $\mathcal{C}$ under
finite sums, shifts and cofibres, then $\overline{F}$ is an equivalence.
The inverse of $\overline{F}$ is given by $X \mapsto \Hom_{\mathcal{C}}(F(-),X)$. 
\item\label{en:stable-restriction}
The functor  
\[
 \mathcal{R} \colon \Map_{\Alg(\Cat_{D(\Lambda)})^{\mathrm{st}}}
    (\Stab_{\Lambda}(\mathcal{A}),\mathcal{C})
 \to 
 \Map_{\Alg(\Cat_{D(\Lambda)})}
    (\mathcal{A},\mathcal{C});\  G \mapsto G \circ y_{\mathcal{A}}
\]
is an equivalence. 
\end{enumerate}
\end{lem}
\begin{proof}
In \ref{en:stable-extension}, the existence and uniqueness of $F_!$ follow
from \cite[Theorem~8.5.3]{HinColDay}. 
Since $\mathcal{C}$ is stable, $\Hom_{\mathcal{C}}(c,-)$ is exact for $c \in \mathcal{C}$. Hence $Y_{\mathcal{C}}$ is exact, and its essential image is stable. 
The functor $F_!$ is exact by \cite[Proposition~1.1.4.1]{LurHA}, since
it preserves colimits. As $F_!$ sends $h_x$ to $h_{F(x)}$,
it carries $\Stab_{\Lambda}(\mathcal{A})$ into the image of 
$Y_{\mathcal{C}}$, which is stable. 
Since $Y_{\mathcal{C}}$ is fully faithful and monoidal, 
the required $\overline{F}$ is induced. 

To show \ref{en:stable-equivalence}, we first prove that 
\[
 \Hom_{\Stab_{\Lambda}(\mathcal{A})}(M,N)
 \to\Hom_{\mathcal{C}}(\overline{F} (M),\overline{F} (N)) 
\]
is an equivalence for 
$M,N \in \Stab_{\Lambda}(\mathcal{A})$. 
If $M,N$ are in the image of $y_{\mathcal{A}}$, 
it follows from the full faithfulness of 
$\overline{F} \circ y_{\mathcal{A}}\simeq F$. 
This implies the claim by the exactness in $M$ and $N$. 
So $\overline{F}$ is fully faithful. 
Then $\overline{F}$ is an equivalence, since 
the essential image is stable and contains the generators $F(\mathcal{A})$. 
The description of the inverse follows from 
the natural equivalences 
\[
 M \xrightarrow{\sim} \Hom_{\Stab_{\Lambda}(\mathcal{A})}(y_{\mathcal{A}}(-),M)
 \xrightarrow{\sim}\Hom_{\mathcal{C}}(F(-),\overline{F} (M)) 
\]
for $M \in \Stab_{\Lambda}(\mathcal{A})$. 

To show \ref{en:stable-restriction}, 
we define 
\[
\mathcal{E} \colon 
\Map_{\Alg(\Cat_{D(\Lambda)})}
(\mathcal{A},\mathcal{C}) \to 
\Map_{\Alg(\Cat_{D(\Lambda)})^{\mathrm{st}}}
(\Stab_{\Lambda}(\mathcal{A}),\mathcal{C}) 
\]
by $\mathcal{E}(F)=\overline{F}$. 
Then $\mathcal{R}\circ \mathcal{E}\simeq\id$.
For $G \in \Map_{\Alg(\Cat_{D(\Lambda)})^{\mathrm{st}}}
(\Stab_{\Lambda}(\mathcal{A}),\mathcal{C})$, 
we have 
\[
\begin{aligned}
 Y_{\mathcal{C}} \circ \mathcal{E} (\mathcal{R}(G))
 &=Y_{\mathcal{C}}\circ \overline{G \circ y_{\mathcal{A}}}
 \simeq (G \circ  y_{\mathcal{A}})_!|_{\Stab_{\Lambda}(\mathcal{A})}\\
 &\simeq G_!\circ\bigl((y_{\mathcal{A}})_!|_{\Stab_{\Lambda}(\mathcal{A})}\bigr)
 \simeq G_! \circ Y_{\Stab_{\Lambda}(\mathcal{A})} \circ \overline{y_{\mathcal{A}}}
 \simeq Y_{\mathcal{C}} \circ G \circ \overline{y_{\mathcal{A}}}.
\end{aligned}
\]
Since $Y_{\mathcal{C}}$ is fully faithful, we obtain 
$\mathcal{E}(\mathcal{R}(G))\simeq G \circ \overline{y_{\mathcal{A}}}$. 
By \ref{en:stable-equivalence}, $\overline{y_{\mathcal{A}}}$ is an autoequivalence of 
$\Stab_{\Lambda}(\mathcal{A})$. 
Thus $\mathcal{E}\circ \mathcal{R}$ is an equivalence,
and so is $\mathcal{R}$. 
\end{proof}

Let $\Mod^{\gr}_{\Lambda}$ be 
the category of $\mathbb{Z}$-graded $\Lambda$-modules 
with the symmetry isomorphism given by the Koszul sign rule. 
The following lemma is 
an unbounded variant of \cite[Proposition~4.14]{BSSVanperv}. 

\begin{lem}\label{lem:unbounded-weight-splitting}
\setlength{\emergencystretch}{1em}
Assume that $\Lambda$ is a field. Let $\lambda$ be an element of $\Lambda^\times$ having infinite order. 
Let $\mathcal{P}_{\lambda}$ be the full symmetric monoidal subcategory of  $\operatorname{Fun}(\mathsf{B}\mathbb{Z},D(\Lambda))$ consisting of 
objects $K$ such that the generator $1 \in \mathbb{Z}$ acts on $H^i(K)$ by 
$\lambda^i$ for every $i\in\mathbb{Z}$. 
Then we have 
a symmetric monoidal equivalence 
\[
 H^\bullet \colon \mathcal{P}_{\lambda} \simeq \Mod^{\gr}_{\Lambda} 
\]
with an inverse given by
\[
 I(M)=\bigoplus_{i\in\mathbb{Z}}(M_i,\lambda^i)[-i], 
\]
where $(M_i,\lambda^i)$ denotes $M_i$ in degree zero with action of $1 \in \mathbb{Z}$ by $\lambda^i$. 
\end{lem}
\begin{proof}
Under $\operatorname{Fun}(\mathsf{B}\mathbb{Z},D(\Lambda)) \simeq D(\Lambda[t,t^{-1}])$, let $K_{\lambda^i}$ be the localization
of $K \in \mathcal{P}_{\lambda}$ at $(t-\lambda^i)$. 
Since the powers of $\lambda$ are distinct, 
we have $K_{\lambda^i} \simeq (H^i(K),\lambda^i)[-i]$ canonically. The natural maps
\[
 K\longrightarrow\prod_{i\in\mathbb{Z}} K_{\lambda^i}
 \longleftarrow\bigoplus_{i\in\mathbb{Z}} K_{\lambda^i} \simeq I(H^\bullet(K))
\]
are equivalences in $\mathcal{P}_{\lambda}$ 
since only $K_{\lambda^i}$ contributes in degree $i$. 
Combined with $H^\bullet \circ I=\id$, this proves the equivalence. 
\end{proof}

\subsection{Realization}\label{sec:word-model}
For the rest of this paper, we assume that $\Lambda=\overline{\mathbb{Q}}_{\ell}$ again. 
Let $\mathscr{U}_{D(\Lambda)}(W,V)$ be the $D(\Lambda)$-enriched category with the same objects as $\mathscr{U}(W,V)$ defined by 
\[
\operatorname{Hom}_{\mathscr U_{D(\Lambda)}(W,V)}(U,U')
=
\bigoplus_{d\in\mathbb Z}
\operatorname{Hom}^{\gr}_{R\text{-}R}
(U,U'\langle d\rangle)[-d].
\]
Then we have 
$\mathscr{U}_{D(\Lambda)}(W,V) \in \Alg(\Cat_{D(\Lambda)})$. 
We put 
\begin{equation}\label{eq:model}
 \mathscr{M}(W,V)=\Stab_{\Lambda}(\mathscr{U}_{D(\Lambda)}(W,V)) 
 \in\Alg(\Cat_{D(\Lambda)})^{\mathrm{st}}.
\end{equation}
For $U,U' \in \mathscr{U}_{D(\Lambda)}(W,V)$ and $i,j \in \mathbb{Z}$, 
we have 
\begin{equation}\label{eq:BS-envelope-Hom}
\begin{split}
 H^0 \Hom_{\mathscr{M}(W,V)}(h_U[i],h_{U'}[j])
 &\cong H^{j-i}\Hom_{\mathscr{U}_{D(\Lambda)}(W,V)}(U,U')\\
 &=\Hom^{\gr}_{R\text{-}R}(U \langle i\rangle,U'\langle j \rangle) 
\end{split}
\end{equation}
by \eqref{eq:enriched-yoneda}. 

\begin{prop}\label{prop:geometric-model}
There is an exact $\Lambda$-linear monoidal equivalence
\[
 A_G \colon \mathcal{D}_G\xrightarrow{\sim}\mathscr{M}(W_G,V_G(-1)) 
\]
with $A_G(C_{\underline{s}})\simeq h_{U_{\underline{s}}}$ for 
$\underline{s}\in\mathrm{Ex}(S_G)$. 
The restriction of $A_G$ to $\mathscr{H}_G^{\mathrm{ss}}$ agrees with 
$\mathsf{H}_G$ 
under the identification given by \eqref{eq:word-hypercohomology} and 
\eqref{eq:BS-envelope-Hom}. 
\end{prop}
\begin{proof}
Let
\[
\chi_{\ell}\colon \Aut(k)\longrightarrow\mathbb{Z}_{\ell}^{\times}
\]
be the $\ell$-adic cyclotomic character. 
We note that the image of $\chi_{\ell}$ is infinite. 
We choose $\sigma\in\Aut(k)$ such that 
$\chi_{\ell}(\sigma)^{-1}$ has infinite order,  
and put $\lambda=\chi_{\ell}(\sigma)^{-1}$. 
Then the action of $\sigma$ 
on $H^2(\mathsf{B}\mathbb{G}_m,\Lambda)\simeq L_k^{-1}$ 
is multiplication by $\lambda$. 
Let $\mathcal{P}_{\lambda}$ be as in Lemma~\ref{lem:unbounded-weight-splitting}. 

Let $\mathscr{C}_G$ be the full monoidal $D(\Lambda)$-enriched subcategory 
of $\mathcal{D}_G$ consisting of $C_{\underline{s}}$ for 
$\underline{s} \in \mathrm{Ex}(S_G)$. 
Since we can define \eqref{eq:piZF} over the prime field of $k$, 
the element $\sigma$ acts on  $\Hom_{\mathscr{C}_G}(C_{\underline{s}},C_{\underline{t}})$. 
By Proposition~\ref{prop:semisimple-realization}, 
\eqref{eq:susp} and \eqref{eq:word-hypercohomology}, 
we have an isomorphism 
\begin{equation}\label{eq:HdHomgr}
H^d \Hom_{\mathscr{C}_G}(C_{\underline{s}},C_{\underline{t}}) 
\xrightarrow{\sim}\Hom^{\gr}_{R_G\text{-}R_G}
(U_{\underline{s}},U_{\underline{t}}\langle d\rangle), 
\end{equation}
which is compatible with the action of $\sigma$. 
Let $1 \in \mathbb{Z}$ act on 
$\Hom_{\mathscr{C}_G}(C_{\underline{s}},C_{\underline{t}})$ 
by $\sigma^2$. 
Then, by \eqref{eq:HdHomgr} and Proposition~\ref{prop:cartan-transport}\ref{en:mult}, 
the action of $1 \in \mathbb{Z}$ 
on $H^{2r} \Hom_{\mathscr{C}_G}(C_{\underline{s}},C_{\underline{t}})$ 
is multiplication by 
$\lambda^{2r}$, and $H^d \Hom_{\mathscr{C}_G}(C_{\underline{s}},C_{\underline{t}})$ vanishes if $d$ is odd.  
Thus we have a monoidal $\mathcal{P}_{\lambda}$-enrichment of
$\mathscr{C}_G$, which we write $\mathscr{C}_{G,\mathcal{P}_{\lambda}}$. 

Let $\mathscr{C}'_G$ be the monoidal $D(\Lambda)$-enriched category 
with the same objects as $\mathscr{C}_G$ and 
\[
 \Hom_{\mathscr{C}'_G}(X,Y)
 =\bigoplus_{d\in\mathbb{Z}}H^d\Hom_{\mathscr{C}_G}(X,Y)[-d]
\]
with zero differential. 
Let 
$\mathcal{F} \colon \mathcal{P}_{\lambda}\to D(\Lambda)$ 
be the forgetful functor. 
By Lemma~\ref{lem:unbounded-weight-splitting}, we have 
a symmetric monoidal natural equivalence 
$\mathcal{F} \simeq \mathcal{F} \circ I \circ H^{\bullet}$. 
From this equivalence and $\mathscr{C}_{G,\mathcal{P}_{\lambda}}$ 
we obtain a monoidal equivalence 
\begin{equation}\label{eq:CGC'G}
\mathscr{C}_G
\simeq 
\mathscr{C}'_G
\end{equation}
using \cite[Corollary~5.7.11]{GeHaEnrInfty}. 
By Proposition~\ref{prop:semisimple-realization}, we have a 
monoidal equivalence 
\begin{equation}\label{eq:C'GUD}
 \mathscr{C}'_G
 \simeq
 \mathscr{U}_{D(\Lambda)}(W_G,V_G(-1)) 
\end{equation}
sending $C_{\underline{s}}$ to $U_{\underline{s}}$. 
We define $E_G$ as the composite 
\[
 E_G \colon \mathscr{C}_G
 \xrightarrow[\eqref{eq:CGC'G}]{\sim}
 \mathscr{C}'_G
 \xrightarrow[\eqref{eq:C'GUD}]{\sim} 
 \mathscr{U}_{D(\Lambda)}(W_G,V_G(-1)). 
\]
Since the objects of $\mathscr{C}_G$ generate 
$\mathcal{D}_G$ by Lemma~\ref{lem:generate}, 
applying Lemma~\ref{lem:monoidal-stable-envelope}\ref{en:stable-equivalence} 
to the composition of 
$E_G^{-1}$ with $\mathscr{C}_G\hookrightarrow\mathcal{D}_G$, 
we obtain a monoidal equivalence 
\begin{equation}
 \mathscr{M}(W_G,V_G(-1)) \xrightarrow{\sim} \mathcal{D}_G, 
\end{equation} 
whose inverse 
$A_G$ is given by 
$A_G(Z)(U_{\underline{t}})=\Hom_{\mathcal{D}_G}(C_{\underline{t}},Z)$. 
Thus we have 
$A_G(C_{\underline{s}})\simeq h_{U_{\underline{s}}}$. 
The last claim follows from the construction. 
\end{proof}

\begin{rem}
In \cite[Remark~72]{SchEquFl}, 
a Betti analogue over $\mathbb{C}$ of 
a non-monoidal version of Proposition \ref{prop:geometric-model} is proved.  
In Proposition \ref{prop:geometric-model}, we constructed a monoidal equivalence using a Galois action. 
\end{rem}

\subsection{Equivalence of derived categories}\label{sec:derived}
Let $\psi$ and $\theta$ be as in Proposition~\ref{prop:cartan-transport}. 
Then $T_{\theta}$ in Proposition~\ref{prop:cartan-transport} 
induces 
\[
 T_{\theta} \colon \mathscr{U}_{D(\Lambda)}(W,V) \simeq \mathscr{U}_{D(\Lambda)}(W',V'), 
\]
and extends to an exact $\Lambda$-linear monoidal equivalence
\[
 T_{\theta} \colon \mathscr{M}(W,V)\xrightarrow{\sim}\mathscr{M}(W',V')
\]
by Lemma~\ref{lem:monoidal-stable-envelope}\ref{en:stable-equivalence}. 
For every
$\underline{s}\in\mathrm{Ex}(S)$, the isomorphism
$\iota_{\theta,\underline{s}}$ in Proposition~\ref{prop:cartan-transport} induces a canonical identification 
\begin{equation}\label{eq:Tthetah}
 T_{\theta}(h_{U_{\underline{s}}})\simeq h_{U'_{\psi(\underline{s})}}.
\end{equation}
Let $\psi \colon (W_G,S_G)\simeq(W_{G'},S_{G'})$ be as in \S \ref{ssec:Eqtru}. 

\begin{thm}\label{thm:general-derived}
We fix a $\psi$-equivariant isomorphism 
$\vartheta \colon V_G\otimes_{\Lambda} L_k^{-1} 
\xrightarrow{\sim}V_{G'}\otimes_{\Lambda} L_{k'}^{-1}$. 
Then there is an exact $\Lambda$-linear monoidal equivalence
$F_{\vartheta} \colon \allowbreak \mathcal{D}_G\xrightarrow{\sim}\mathcal{D}_{G'}$ 
equipped with a monoidal natural equivalence 
\[
 \gamma \colon A_{G'}\circ F_{\vartheta}\xrightarrow{\sim}T_{\vartheta}\circ A_G, 
\]
where $A_G$ and $A_{G'}$ are the equivalences in Proposition~\ref{prop:geometric-model}. 
The functor $F_{\vartheta}$ is perverse $t$-exact and satisfies 
$F_{\vartheta}(\IC_{G,w})\cong\IC_{G',\psi(w)}$ for all $w\in W_G$. 
\end{thm}
\begin{proof}
We put 
\[
 F_{\vartheta}=A_{G'}^{-1}\circ T_{\vartheta}\circ A_G
 \colon\mathcal{D}_G\xrightarrow{\sim}\mathcal{D}_{G'}. 
\]
This is an exact $\Lambda$-linear monoidal equivalence. 
Then $\gamma$ is induced from the counit 
$A_{G'}\circ A_{G'}^{-1}\xrightarrow{\sim}\id$. 

For $\underline{s}\in\mathrm{Ex}(S_G)$, 
we have 
\[
 F_{\vartheta}(C_{\underline{s}})
 \simeq  C_{\psi(\underline{s})} 
\]
by Proposition~\ref{prop:geometric-model} and \eqref{eq:Tthetah}. 
Therefore 
$F_{\vartheta}$ restricts to a monoidal
equivalence
$F_{\vartheta}|_{\mathscr{H}_G^{\mathrm{ss}}} \colon \mathscr{H}_G^{\mathrm{ss}}\xrightarrow{\sim}\mathscr{H}_{G'}^{\mathrm{ss}}$ 
by Lemma~\ref{lem:generate}. 
By Proposition~\ref{prop:geometric-model}, 
$\gamma$ induces a monoidal natural isomorphism 
\begin{equation}\label{eq:semisimple-derived-compatibility}
 \mathsf{H}_{G'}\circ F_{\vartheta}|_{\mathscr{H}_G^{\mathrm{ss}}} 
 \xrightarrow{\sim} T_{\vartheta}\circ\mathsf{H}_G.
\end{equation}
Then, for $w\in W_G$, we have 
\[
 \mathsf{H}_{G'}(F_{\vartheta}(\IC_{G,w}))
 \simeq T_{\vartheta}(B_w)
 \simeq B'_{\psi(w)}
 \simeq \mathsf{H}_{G'}(\IC_{G',\psi(w)}) 
\]
by Proposition~\ref{prop:cartan-transport}\ref{en:Bmatch}, 
Proposition~\ref{prop:semisimple-realization} and \eqref{eq:semisimple-derived-compatibility}. 
Hence we have $F_{\vartheta}(\IC_{G,w})\cong\IC_{G',\psi(w)}$ by 
the full faithfulness of $\mathsf{H}_{G'}$. 
The perverse $t$-exactness follows from this. 
\end{proof}

\begin{rem}\label{rem:derived-cell-comparison}
We put $c'=\psi(c)$ as in \S \ref{ssec:Eqtru}. 
In the proof of Theorem~\ref{thm:general-derived}, 
we have a monoidal natural isomorphism 
$F_{\vartheta}|_{\mathscr{H}_G^{\mathrm{ss}}}\simeq 
F_{\vartheta}^{\mathrm{ss}}$. 
Hence $F_{\vartheta}$ induces a monoidal equivalence
$(F_{\vartheta})_c\colon\mathcal{C}_{G,c}\xrightarrow{\sim}\mathcal{C}_{G',c'}$
and a monoidal natural isomorphism
\begin{equation}\label{eq:HFTH}
\mathsf{H}_{G',c'}\circ(F_{\vartheta})_c
\xrightarrow{\sim}(T_{\vartheta})_c\circ\mathsf{H}_{G,c} 
\end{equation}
as in the proof of Theorem~\ref{thm:independent-cells}. 
Let $\theta \colon V_{G^{\mathrm{der}}}\otimes_{\Lambda} L_k^{-1}
\xrightarrow{\sim}V_{G'^{\mathrm{der}}}\otimes_{\Lambda} L_{k'}^{-1}$ 
be the isomorphism induced by $\vartheta$. 
Taking composition with $r_{G',c'}^{\mathrm{S}}$, 
we obtain 
\begin{equation}\label{eq:SFvarTS}
 S_{G',c'}\circ(F_{\vartheta})_c
\xrightarrow{\sim} T_{\theta ,c} \circ S_{G,c} 
\end{equation}
from \eqref{eq:HFTH}. 
Hence $(F_{\vartheta})_c$ is identified with 
$F_{\theta,c}$ in 
Theorem~\ref{thm:independent-cells} by a unique monoidal 
isomorphism compatible with \eqref{eq:SFvarTS} and \eqref{eq:cell-specialization-comparison}. 
\end{rem}

\noindent
Naoki Imai\\
Graduate School of Mathematical Sciences, The University of Tokyo, 
3-8-1 Komaba, Meguro-ku, Tokyo, 153-8914, Japan \\
naoki@ms.u-tokyo.ac.jp 

\end{document}